\documentclass[11pt]{article}

\usepackage{hyperref}
\usepackage[normalem]{ulem}
\usepackage{amsthm}
\usepackage{amsmath}
\usepackage{amssymb}
\usepackage{bm}
\usepackage{mathrsfs}
\usepackage{amsfonts}
\usepackage{mathtools}
\usepackage{graphicx}
\usepackage{tikz}
\usetikzlibrary{arrows,calc,decorations.pathmorphing}
\usepackage{enumitem}
\usepackage{comment}
\usepackage{caption}
\usepackage{titlesec}
\usepackage{upgreek}
\usepackage{fullpage}
\usepackage{appendix}
\usepackage[capitalise]{cleveref}

\titleformat{\section}[hang]{\normalfont\bfseries}{\thesection.}{.5em}{}[]
\titlespacing{\section}{\parindent}{3ex plus .1ex minus .2ex}{1em}

\titleformat{\subsection}[runin]{\normalfont\itshape}{\thesubsection.}{.5em}{}[.]
\titlespacing{\subsection}{\parindent}{3ex plus .1ex minus .2ex}{1em}

\newtheorem{theorem}{Theorem}

\newtheorem{lemma}[theorem]{Lemma}

\newtheorem{corollary}[theorem]{Corollary}

\theoremstyle{definition}

\theoremstyle{remark}

\numberwithin{theorem}{section}

\newcommand{\unit}{1\!\!1}
\newcommand{\vep}{\varepsilon}

\newcommand{\E}{\mathbb{E}}
\newcommand{\prob}{\textsf{\upshape Pr}}

\newcommand{\Gnp}{\mathcal{G}(n,p)}

\newcommand{\ER}{Erd\H{o}s-R\'e{}nyi}

\newcommand{\gp}{\textup{gp}}

\title{Sets in General Position in Binomial Random Graphs}

\author{
Austin Eide\thanks{Department of Mathematics, Toronto Metropolitan University, Toronto, ON, Canada; e-mail: austin.eide1@gmail.com},
Pawe\l{} Pra\l{}at\thanks{Department of Mathematics, Toronto Metropolitan University, Toronto, ON, Canada; e-mail: pralat@torontomu.ca}
}

\begin{document}

\maketitle

\begin{abstract}
For a graph $G = (V,E)$, a subset $S \subseteq V$ is in \textit{general position} if no three vertices in $S$ lie on a common shortest path in $G$. The \textit{general position number} $\gp(G)$ is the size of a largest general position set in $G$. We study the general position number of the \ER~random graph $\Gnp$ in the regime $d = d(n) = (n-1)p \ge n^{\vep}$ and $d \le (1-\vep)n$ for some fixed, arbitrarily small $\vep>0$. When $d \geq n^{1/3 + \vep}$, we show that $\gp(\Gnp)$ is asymptotic to the larger of $\alpha(\Gnp)$ and $\omega(\Gnp)$ with high probability (w.h.p.), where $\alpha(\cdot)$ and $\omega(\cdot)$ denote the independence and clique numbers, respectively. For $d \leq n^{1/3 - \vep}$, we determine $\gp(\Gnp)$ up to a constant factor w.h.p., excluding cases where $d$ is very close to $n^{1/(2k+1)}$ for some integer $k \geq 2$. These results reveal a non-monotone dependence of the general position number on the edge density.
\end{abstract}

\section{Introduction}

In geometry, a set of points in the plane is said to be in \textit{general position} if no $3$ of them lie on a common (affine) line. More generally, a set of points in $d$-dimensional space is in general position if no $d+1$ of them lie on a common ($(d-1)$-dimensional) hyperplane. While simple, sets of points in general position and natural extensions of this notion have motivated many challenging problems in combinatorics and discrete geometry.

One of the most basic is the \textit{no three in line} problem on the two-dimensional square grid, which asks for the largest subset of $[n] \times [n]$ in general position, where $[n]=\{1, \ldots, n\}$ is the set of the $n$ smallest positive integers. Originally posed by Dudeney~\cite{dudeney1917amusements} over a century ago, it remains a significant open problem (indeed, it appears as Problem 72 on Ben Green's list of \textit{100 Open Problems} \cite{green2024open}). It is easy to see that $2n$ is an upper bound: the grid is covered by $n$ horizontal lines, each of which can contain at most $2$ points of the set. The best asymptotic lower bound is $(1-o(1))\frac{3n}{2}$, established via an algebraic construction by Hall, Jackson, Sudbery, and Wild in 1975~\cite{hall1975some}. More recently, Grebennikov and Kwan \cite{grebennikov2026no}, studying a relaxed version of the problem, showed that for $10^{37} \leq k \leq n$, there exists a subset of $[n] \times [n]$ of size exactly $kn$ such that no $(k+1)$ points in the set lie on a common line. This is optimal: an upper bound of $kn$ follows from the same argument as above. This result was subsequently extended by Ghosal, Goenka, Grebennikov, Keevash, Kwan, and Pham~\cite{ghosal2026no}, who proved the same conclusion for every $3\leq k\leq n$ once $n$ is sufficiently large.

We also mention a classical result of Erd\H{o}s and Szekeres~\cite{erdos1935combinatorial}, which states that for any $k \geq 3$, and any sufficiently large set of points in the plane in general position contains $k$ points which form the vertices of a convex polygon. Similar in spirit is the \textit{big-line-big-clique} conjecture~\cite{kara2005chromatic}, which posits that for any fixed $k$ and $\ell$ both at least $2$, any sufficiently large finite set of points in the plane contains either $\ell$ collinear points (a \textit{big line}) or $k$ mutually visible points (a \textit{big clique}, in the sense that these points form a clique in the \textit{visibility graph} of the point set; two points are visible if the open segment joining them contains no other point of the given set). A variety of cases of this conjecture have been established (\cite{Abel2011,Barat2015,Bonnet2026}), though the general problem remains open.

One can also define a notion of collinearity in general metric spaces: here we say that three distinct points are collinear if $d_G(u,w) = d_G(u,v) + d_G(v,w)$ for some suitable ordering of $u,v,w$. In other words, three distinct points are collinear if one lies on a \textit{geodesic}, or shortest path, connecting the other two. This perspective naturally gives rise to a notion of \textit{general position} for sets of points in a metric space, and in this work we focus on general position sets for graphs (equipped with the usual graph distance metric). We have the following natural definition: for a graph $G = (V,E)$, we say that $S \subseteq V$ is in \textit{general position}, or is a \textit{general position set}, if no three vertices in $S$ lie on a common shortest path in $G$. The \textit{general position number} $\gp(G)$ is the size of a largest general position set in $G$. Note that, unlike the Euclidean setting, a pair of vertices in a graph may be joined by multiple shortest paths, which gives the problem an added layer of complexity.

This graph parameter has been introduced (seemingly independently) at least three times: by K\"{o}rner~\cite{korner1995extremal} in 1995, who studied the problem for the $n$-dimensional hypercube, as well as Chandran and Parthasarathy~\cite{parthasarathy2016geodesic} (2016, with different terminology), and Manuel and Klav\v{z}ar~\cite{manuel2018general} (2018), each of which provides bounds on $\gp(G)$ for general graphs and results for specific graph families. Since these more recent papers, there has been a proliferation of work on this parameter and its variants; at risk of omission, we point the reader to the thorough survey~\cite{klavvzar2025general} for an overview.

Notably, to our knowledge the general position number of random graphs has not been studied before, although it was suggested by the research community working on this graph parameter~\cite{James}. Random graphs provide insight into properties of ``typical'' or average-case graphs, which is useful, for instance, in the development of null and generative models for real-world complex networks~\cite{kaminski2021mining}. The \ER~random graph $\Gnp$ in particular can be used to describe how certain graph parameters depend on the \textit{edge density} $p$. Indeed, for a given graph parameter $\gamma$ and density $p$ (possibly dependent on $n$), a typical research objective is to determine a function $f(n,p)$ such that $\gamma(\Gnp) = (1+o(1))f(n,p)$ or $\gamma(\Gnp) = \Theta(f(n,p))$ \textit{with high probability} (henceforth, w.h.p.)\footnote{An event holds with high probability if it holds with probability tending to one as $n \to \infty$.}. Since $\Gnp$ has $(1+o(1))\binom{n}{2}p$ edges w.h.p.\ (provided $p$ is not too small with respect to~$n$), one can interpret results of this type as stating that \textit{almost all} graphs of density $(1+o(1))p$ have $\gamma$ asymptotic to, or within a constant factor of, $f(n,p)$. Moreover, when $p = 1/2$, statements of this type translate to statements about \textit{almost all graphs}, since $\mathcal{G}(n,1/2)$ is the uniform probability space over all labelled graphs on the vertex set $[n]$. We study the general position number of $\Gnp$ from this perspective. 

Our results show that, similar to other graph parameters which depend directly on the graph distance metric, $\gp(\Gnp)$ is \textit{non-monotonic} with respect to the density parameter $p$. To see why this can arise, consider the effect of adding a single edge has on the general position number of a graph $G$. The new edge can destroy existing general position sets, since its addition may complete a new shortest path containing a given triple of vertices $u,v,w$. But it can also create new ones, since a shortest path containing $u,v,w$ in the original graph may not be a shortest path after adding an edge. Thus the general position number is in general not monotonic with respect to edge addition.

In $\Gnp$ we find mixed behaviour. More precisely, when $d = d(n) = (n-1)p = n^{x + o(1)}$ for a fixed $x \in (0,1)$, our results show that $\gp(\Gnp) = n^{y+o(1)}$ w.h.p., where $y = 1-kx$ whenever $\frac {1}{2k+1} < x < \frac {1}{2k-1}$ for any integer $k \geq 1$. The exponent $y$ is thus decreasing in $x$ on the intervals $( \frac {1}{2k+1}, \frac {1}{2k-1})$ with (upward) jump discontinuities at the points $x = \frac{1}{2k+1}$, $k \geq 1$. These transition points correspond to changes in the typical diameter of $\Gnp$. See \cref{fig:exponent}, which illustrates the characteristic ``sawtooth" behaviour of the exponent $y$ as a function of $x$. A similar phenomenon arises in \textit{localization} problems on $\Gnp$, where the goal is to identify or locate vertices based on distance information. Examples include the metric dimension and its variants (\cite{bollobas2013metric,odor2021sequential,eide2027multiset}) pursuit-evasion games (\cite{luczak2010chasing,pralat2015containment,dudek2022localization}), and graph search and reconstruction problems (\cite{kim2015balls,dereniowski2023edgequeries,krivelevich2025distancequeries}).

\section{Main Results and Proof Strategy}

\subsection{Statement of the Main Theorem}

Our results pertain to the binomial random graph $\Gnp$, which is formally defined as a distribution over the class of graphs with the set of vertices $[n]:=\{1,\ldots,n\}$ in which every pair $\{i,j\} \in \binom{[n]}{2}$ appears independently as an edge in $G$ with probability~$p$. We note that $p=p(n)$ can, and often does, depend on $n$. 

Throughout, we write $d = d(n) = (n-1)p$ for the expected degree of $\Gnp$, and let $\vep$ denote an arbitrarily small positive constant. For a graph $G$, we write $\alpha(G)$ and $\omega(G)$ for the independence number and clique number of $G$, respectively. Our main result, \cref{thm:main_theorem}, determines $\gp(\Gnp)$ up to a $(1+o(1))$ multiplicative factor w.h.p.\ for $n^{1/3 + \vep} \leq d \leq (1-\vep)n$, and up to a constant factor when $n^{\vep} \le d \leq n^{1/3 -\vep}$, excluding cases where $d$ is very close to $n^{1/(2k+1)}$ for some integer $k \geq 2$. The precise statement is below. 

\begin{theorem}\label{thm:main_theorem}
	Let $d = d(n) = (n-1)p$ and $\vep>0$ be an arbitrarily small constant.
	\begin{enumerate}
		\item[(a)] If $d = \Omega(n)$ and $d \leq (1-\vep)n$, then w.h.p.
		$$
			\gp(\Gnp) = (1+o(1))2 \log_{1/\beta}(n),
		$$
		where $\beta = \max\{p,1-p\}$. In particular, $\gp(\Gnp) = (1+o(1))\max\{\alpha(\Gnp), \omega(\Gnp) \}$.
		\item[(b)] If $d = o(n)$ and $d \geq n^{1/3 + \vep}$, then w.h.p.
		$$
			\gp(\Gnp) = (1+o(1))\frac{2n\log d}{d}.
		$$
		In particular, $\gp(\Gnp) = (1+o(1))\alpha(\Gnp)$.
		\item[(c)] If $n^{1/(2k+1) + \vep} \leq d \leq n^{1/(2k-1)-\vep}$ for some integer $k \geq 2$, then w.h.p.
		$$
			(1+o(1))\frac{nk \log d}{d^{k}} \leq \gp(\Gnp) \leq \frac{12nk\log d}{d^{k}}.
		$$
	\end{enumerate}
\end{theorem}

\begin{figure}[ht]
  \centering
\begin{tikzpicture}[x=8cm,y=5cm,font=\small,line cap=butt]
  \draw[line width=0.4pt] (0,0) -- (1.025,0);
  \draw[line width=0.4pt] (0,0) -- (0,0.72);
  \node[right] at (1.025,0) {$x$};
  \node[above] at (0,0.72) {$y$};
  \foreach \pos/\lab in {0/0,0.111111/{\frac19},0.2/{\frac15},
                         0.333333/{\frac13},0.5/{\frac12},
                         0.142857/{\frac17},1/1}{
    \draw[line width=0.4pt] (\pos,0) -- ++(0,-0.009);
    \node[below=3pt] at (\pos,0) {$\lab$};
  }
  \foreach \pos/\lab in {0/0,0.333333/{\frac13},0.5/{\frac12},
                         0.666667/{\frac23}}{
    \draw[line width=0.4pt] (0,\pos) -- ++(-0.006,0);
    \node[left=3pt] at (0,\pos) {$\lab$};
  }
  \foreach \k in {1,...,1000}{
    \draw[line width=0.7pt]
      ({1/(2*\k+1)},{(\k+1)/(2*\k+1)}) --
      ({1/(2*\k-1)},{(\k-1)/(2*\k-1)});
  }
  \foreach \k in {1,...,20}{
    \pgfmathsetmacro{\endpointsize}{min(1.5,40/(\k*\k))}
    \pgfmathsetmacro{\endpointstroke}{min(0.45,12/(\k*\k))}
    \draw[fill=white,line width=\endpointstroke pt]
      ({1/(2*\k+1)},{(\k+1)/(2*\k+1)})
      circle[radius=\endpointsize pt];
    \draw[fill=white,line width=\endpointstroke pt]
      ({1/(2*\k-1)},{(\k-1)/(2*\k-1)})
      circle[radius=\endpointsize pt];
  }
  \draw[fill=white,line width=0.45pt] (0,0.5) circle[radius=1.5pt];
\end{tikzpicture}
\caption{The exponent $y$ in $\gp(\Gnp)=n^{y+o(1)}$ as a function of $x$, where $d=n^{x+o(1)}$. Open endpoints indicate excluded values of $x$.}
\label{fig:exponent}
\end{figure}
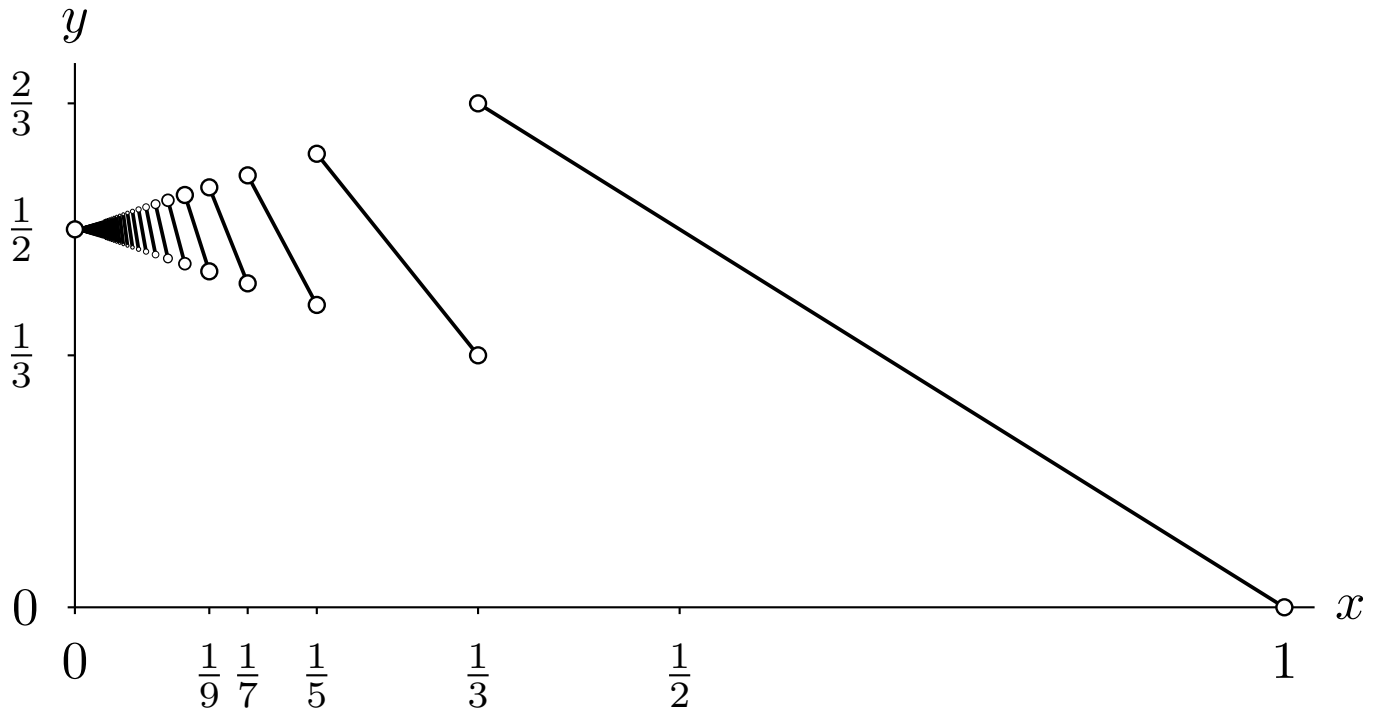

\cref{fig:exponent} shows the exponent $y$ for which $\gp(\Gnp)=n^{y+o(1)}$ when $d=n^{x+o(1)}$. On each interval $\frac{1}{2k+1}<x<\frac{1}{2k-1}$, we have $y=1-kx$. These decreasing linear branches form a sawtooth pattern, with upward jumps between their one-sided limits at $x=\frac{1}{2k+1}$, $k\geq1$. The open endpoints indicate critical exponents not covered by our results. The oscillations diminish as $x\downarrow0$, and $y\to1/2$.

For the ``in particular'' statements in parts~(a) and~(b), it is well known that w.h.p.\ we have $\omega(\Gnp) = (1+o(1))2\log_{1/p}(n)$ and $\alpha(\Gnp) = (1+o(1))2\log_{1/(1-p)}(n)$ for fixed $p \in (0,1)$ \cite{bollobas1976cliques}, and $\alpha(\Gnp) = (1+o(1))\frac{2n\log d}{d}$ for $d = o(n)$ and $d = \omega(1)$ \cite[Section 7.2]{frieze2015introduction}. Let us also point out that in part~(c), w.h.p.\ general position sets are much smaller than $\alpha(\Gnp)$.

Unsurprisingly, $\gp(\Gnp)$ depends intimately on the diameter, and indeed the $3$ parts of \cref{thm:main_theorem} are roughly broken out by this parameter: parts~(a) and~(b) together cover the regime in which $\Gnp$ has diameter in $\{2,3\}$ w.h.p., while part~(c) covers the regimes in which $\Gnp$ has diameter in $\{2k,2k+1\}$ w.h.p.\ for $k \geq 2$. Note that all of our results require $d$ to be sufficiently separated from $n^{1/(2k-1)}$ for $k \geq 1$. These are the points at which the diameter ``jumps'' from $2k$ to $2k-1$, and our arguments break down near these points. 

Put more succinctly, our main result says that for $d = n^{\Omega(1)}$ and $d$ sufficiently separated from $n^{1/(2k-1)}$ for all $k \geq 1$, we have
	$$
		\gp(\Gnp) = \Theta\left( \frac{n \log d}{d^{\lfloor D/2 \rfloor}} \right) \quad \text{w.h.p.}
	$$
where $D = \textup{Diam}(\Gnp)$. This explains why we do not require separation of $d$ from $n^{1/2k}$: at these points $D$ jumps, but $\lfloor D/2 \rfloor$ does not. For convenience and reference later, we cite a classical result of Bollob{\'a}s which determines the diameter of $\Gnp$ w.h.p.\ in the regimes we study. 

\begin{lemma}[\protect{\cite[Corollaries 10.11 and 10.12]{bollobas1998random}}]\label{lem:diameter}
	Let $d = d(n) = (n-1)p$ and let $D = D(n) = \textup{Diam}(\Gnp)$.
	\begin{enumerate}
		\item[(a)] Suppose $\frac{d^{2}}{n} - 2\log n \to \infty$ and $n^{2}(1-p) \to \infty$. Then $D = 2$ w.h.p.
		\item[(b)] Suppose that for some integer-valued function $k = k(n) \geq 3$ satisfying $\frac{\log n}{k} - 3 \log\log n \to \infty$ we have
		$$
			\frac{d^{k-1}}{n} - 2\log n \to -\infty \quad\text{ and }\quad \frac{d^{k}}{n} - 2\log n \to \infty,
		$$
			then $D = k$ w.h.p.
	\end{enumerate}
\end{lemma}

\subsection{Proof Strategy}\label{sec:proof_strategy} 

We now describe the proof strategy and establish some basic results, starting with parts~(a) and~(b) of \cref{thm:main_theorem}. The following definition is useful for these parts: we say that a graph $H$ is a \textit{cluster graph} if all components of $H$ are cliques. We use the next simple observation relating cluster graphs and general position sets to prove upper bounds on the general position number. 

\begin{lemma}\label{lem:clique_components}
	Let $G = (V,E)$ be a graph. If $S \subseteq V$ is in general position, then the induced subgraph $G[S]$ is a cluster graph. 
\end{lemma}

\begin{proof}
Let $P_{3}$ denote the path graph on three vertices. Note that any induced $P_{3}$ in $G$ is necessarily a shortest path between its endpoints. Thus if $S$ is in general position in $G$, $G[S]$ cannot contain an induced $P_{3}$. This implies that all components of $G[S]$ are cliques. 
\end{proof}

In \cref{sec:small_diam_upper_bound} we show that w.h.p.\ $\Gnp$ contains no induced cluster graph on more than $(1+o(1))2 \log_{1/\beta}(n)$ vertices when $d = \Theta(n)$ with $d \leq (1-\vep)n$, or more than $(1+o(1))2n\log d/d$ when $d = o(n)$ and $d \ge n^{\vep}$. Put another way, w.h.p.\ the largest induced cluster graph in $\Gnp$ essentially corresponds to the largest clique or the largest independent set in these cases. This establishes the upper bounds for parts~(a) and~(b) in \cref{thm:main_theorem}.

For the lower bounds in parts~(a) and~(b) of \cref{thm:main_theorem}, we use the following elementary lemma.

\begin{lemma}\label{lem:small_diameter}
	Let $G = (V,E)$ be a graph. Then any set in $G$ which induces a clique is in general position. Furthermore, if $\textup{Diam}(G) \leq 3$, then any independent set of $G$ is in general position.
\end{lemma}

\begin{proof}
	For the first statement, observe that any path with at least $3$ vertices is not a shortest path between a pair in any clique in $G$. For the second statement, note that any path with at most $3$ vertices includes at most $2$ vertices of any independent set of $G$. 
\end{proof}

Recall that \cref{lem:diameter} gives that the diameter of $\Gnp$ is at most $3$ w.h.p.\ for $d \geq n^{1/3 + \vep}$, with $\vep>0$ being an arbitrarily small constant. This and \cref{lem:small_diameter} easily implies the lower bounds for parts~(a) and~(b) of \cref{thm:main_theorem}.

\begin{corollary}\label{cor:small_diameter_lower}
	Let $\vep>0$ be an arbitrarily small constant. Suppose $d = d(n) = (n-1)p \geq n^{1/3 + \vep}$. Then w.h.p., $\gp(\Gnp) \geq \max\{\alpha(\Gnp),\omega(\Gnp)\}$.
\end{corollary}

\begin{proof}
	By \cref{lem:small_diameter}, $\gp(G) \geq \alpha(G)$ for any graph $G$ of diameter at most $3$, and $\gp(G) \geq \omega(G)$ for any graph. By \cref{lem:diameter} and monotonicity of diameter under edge addition, $\textup{Diam}(\Gnp) \leq 3$ w.h.p.\ for $d \geq n^{1/3 + \vep}$, which finishes the proof.
\end{proof}

Part~(c) of \cref{thm:main_theorem} requires a different approach. Here we seek lower and upper bounds of the order $\frac{n\log(d^{k})}{d^{k}}$. The ``cluster graph'' bound yielded by \cref{lem:clique_components} is no longer good enough, since in this regime $\Gnp$ contains cluster graphs (namely, independent sets) of order $\frac{n\log d}{d}$, much larger than $\frac{n\log(d^{k})}{d^{k}}$ when $k \geq 2$. Instead, we get an upper bound by a direct construction, which we describe in detail in \cref{sec:big_diam_upper_bound}. This is the most technically involved section of the paper. 

For the lower bounds, we use the notion of $b$-\textit{independent sets}. For a graph $G = (V,E)$, a set $S \subseteq V$ is $b$-\textit{independent} if $d_G(v,w)>b$ for all distinct $v,w \in S$. Let $\alpha_{b}(G)$ be the size of a largest $b$-independent set of $G$. Note that $1$-independent sets are just independent sets in the usual sense, so $\alpha_{1}(G) = \alpha(G)$. We have the following simple lemma, which is a generalization of the second statement in \cref{lem:small_diameter}.

\begin{lemma}\label{lem:b_independent}
	For any graph $G$ of diameter at most $D$, $\gp(G) \geq \alpha_{\lfloor D/2 \rfloor}(G)$. 
\end{lemma}

\begin{proof}[Proof of \cref{lem:b_independent}]
	Let $S$ be a $\lfloor D/2 \rfloor$-independent set of a graph $G$ that has diameter at most $D$. Then any path containing at least $3$ vertices of $S$ has length at least $2\cdot(\lfloor D/2\rfloor + 1) \geq  D+1$, and consequently is not a shortest path in $G$.
\end{proof}

When $n^{1/(2k+1) + \vep} \leq d \leq n^{1/(2k-1)-\vep}$ for some integer $k \geq 2$, $D = \textup{Diam}(\Gnp)$ equals $2k$ or $2k+1$ w.h.p. If $d^{2k}/n-2\log n$ tends to $\infty$, then $D=2k$ w.h.p., whereas if it tends to $-\infty$, then $D=2k+1$ w.h.p.\ (see \cref{lem:diameter}).  In the transition window, the diameter need not concentrate
on a single value, but throughout this range $\lfloor D/2 \rfloor = k$ w.h.p. In \cref{sec:big_diam_lower_bound}, we show that w.h.p.\ $\Gnp$ contains a $k$-independent set of size at least $(1+o(1))\frac{n\log(d^{k})}{d^{k}}$ when $d \leq n^{1/(2k-1) - \vep}$, which with \cref{lem:b_independent} provides the lower bound of part~(c) in \cref{thm:main_theorem}. 

We remark that $b$-independent sets of $\Gnp$ were previously studied by Atkinson and Frieze for $b$ fixed and $d = O(1)$ sufficiently large in \cite{atkinson2004independence}, where they show that $\alpha_{b}(\Gnp) = (1+o_{d}(1)) \frac{2n\log d^{b}}{d^{b}}$ w.h.p., where $o_{d}(1)$ indicates a function tending to $0$ as $d \to \infty$. More recently, work of Frieze et al.\ in \cite{frieze2026coloring} on the chromatic number of powers of $\Gnp$ implies that $\alpha_{k}(\Gnp) = \Omega\left(\frac{n\log(d^{k})}{d^{k}}\right)$ for $d = \omega(\log n)$ and $d \leq n^{1/(2k-1)}$ with $k\geq 2$, though they do not provide an explicit constant. As mentioned above, we give an alternative argument using a simple greedy algorithm which constructs a $k$-independent set of size at least $(1+o(1))\frac{n\log(d^{k})}{d^{k}}$ w.h.p.\ in this regime. This algorithm closely mirrors the ``typical'' greedy independent set algorithm, which is well known to produce independent sets in random graphs of only half the optimal size. It is an interesting open question whether in this regime the true value of $\alpha_{k}(\Gnp)$ is asymptotic to $\frac{2n\log(d^{k})}{d^{k}}$ w.h.p., and whether $\gp(\Gnp) = (1+o(1))\alpha_{k}(\Gnp)$. (The work in \cite{frieze2026coloring} also implies that $\alpha_{k}(\Gnp)= O\left(\frac{n\log(d^{k})}{d^{k}}\right)$ w.h.p.) 

Before proceeding, we state a consequence of \textit{Chernoff's bound}, which we use throughout (see, e.g., \cite[Theorem 2.1]{JLR}). Let $X \sim \textrm{Bin}(n,p)$ be a random variable distributed according to a Binomial distribution with parameters $n$ and $p$. For any $t \ge 0$, we have
	\begin{eqnarray}
		\prob( X \ge \E X + t ) &\le& \exp \left( - \frac {t^2}{2 (\E X + t/3)} \right)  \label{chern1} \\
		\prob( X \le \E X - t ) &\le& \exp \left( - \frac {t^2}{2 \E X} \right).\label{chern2}
	\end{eqnarray}
Note that if $t \leq \frac{3 \E X}{2}$, the right-hand side of (\ref{chern1}) is at most $\exp \left( - \frac {t^2}{3 \E X } \right)$; since this also upper bounds (\ref{chern2}), we have the following useful corollary: for any $0 \leq t \leq \frac{3 \E X}{2}$, 
	\begin{equation}\label{chern3}
		\prob(|X - \E X| \geq t ) \leq 2 \exp \left(  - \frac {t^2}{3 \E X } \right).
	\end{equation}

Finally, as is customary in the field of random graphs, we round expressions that must be integers (e.g., indices in $[n]$) up or down to the nearest integer. Since it will generally be clear that the direction of rounding does not affect our computations, we usually leave it unspecified; where more precision is needed, we say so explicitly.

\section{Upper Bounds for Diameters $2$ and $3$}\label{sec:small_diam_upper_bound}

In this section we prove the following result.

\begin{lemma}\label{lem:large_cluster}
	Let $d = d(n) = (n-1)p$ and $\vep > 0$ be an arbitrarily small constant. Let $\delta = \delta(n) = (\log n)^{-1/3} = o(1)$.
	\begin{enumerate}
		\item [(a)] If $d = \Omega(n)$ and $d \leq (1-\vep)n$, then w.h.p.\ $\Gnp$ contains no induced cluster graph on more than $(1+\delta)2\log_{1/\beta}(n)$ vertices, where $\beta = \max\{p,1-p\}$.
		\item [(b)] If $d = o(n)$ and $d = n^{\Omega(1)}$, then w.h.p.\ $\Gnp$ contains no induced cluster graph on more than $(1+\delta)\frac{2n\log d}{d}$ vertices.
	\end{enumerate}
\end{lemma}

As we outlined in \cref{sec:proof_strategy}, by \cref{lem:clique_components} this implies the upper bounds for parts~(a) and~(b) of \cref{thm:main_theorem}. Before proving the main lemma, we establish the following rough bound on the clique number $\omega(\Gnp)$ when $p = o(1)$.

\begin{lemma}\label{lem:clique_number}
	Let $p = o(1)$. W.h.p., $\omega(\Gnp) \leq \frac{2\log(np)}{\log(1/p)} + 4$.
\end{lemma}
\begin{proof}
	Fix an integer $k = k(n) \geq \frac{2\log(np)}{\log(1/p)} + 4$. The probability that $\Gnp$ contains a clique with $k$ vertices is at most
	$$
		\binom{n}{k}p^{\binom{k}{2}} \leq \left(\frac{nep^{(k-1)/2}}{k} \right)^{k} \leq \left(\frac{nep^{\frac{\log(np)}{\log(1/p)} + \frac{3}{2}}}{k} \right)^{k}\leq\left(\frac{ep^{1/2}}{k} \right)^{k} = o(1),
	$$
and the proof is finished. 
\end{proof}

Now we prove \cref{lem:large_cluster}.

\begin{proof}[Proof of \cref{lem:large_cluster}]
We proceed in two cases, chosen to make the computations work; note that these do not coincide exactly with parts~(a) and (b) of the lemma. To start, suppose that $e^{-\sqrt{\log n}} \leq p = \frac {d}{n-1} \leq (1 - \vep) \frac {n}{n-1} \le 1-\vep/2$ for $n$ sufficiently large. This covers all of part~(a), as well as part~(b) for values of $p$ with $p \geq e^{-\sqrt{\log n}}$. We require one technical point before proving the upper bound for this case. We will use the inequality $\log\left(\frac{1}{1-p}\right) \geq p$, valid for all $p \in [0,1)$. If $e^{-\sqrt{\log n}} \le p \le 1/2$, then we have the following: 
	\begin{eqnarray*}
		2\log_{1/\beta}(n) &=& \frac{2\log n}{\log\left(\frac{1}{1-p} \right)}\\
		&\leq& \frac{2\log(n)}{p}\\
        &\leq& \frac{2n\log d + 2n\log\left(\frac{n}{d}\right)}{d}\\
		&=&\frac{2n\log d}{d}\left(1+\frac{\log\left(\frac{n}{d}\right)}{\log d}\right)\\
		&=&\frac{2n\log d}{d}\left(1 + O\left(\frac{\log\left(\frac{1}{p} \right)}{\log n}\right) \right)\\
        &=&\frac{2n\log d}{d}\left(1 + O\left(\frac{1}{\sqrt{\log n}}\right) \right)\\
        &\leq& \frac{2n\log d}{d}\left(1 + \frac{\delta}{3}\right).
	\end{eqnarray*}
In the penultimate line, we use that $\log\left(\frac{1}{p} \right) \leq \sqrt{\log n}$ for $p \geq e^{-\sqrt{\log n}}$, and we note the last line holds for $n$ sufficiently large since $\delta = (\log n)^{-1/3}$. We will show that for $e^{-\sqrt{\log n}} \leq p \leq 1-\vep/2$, $\Gnp$ contains no induced cluster graph of size at least $\left(1+\frac{\delta}{3}\right)2\log_{1/\beta}(n)$. This immediately gives part~(a) of the lemma. By the above and the fact that $\left(1 + \frac{\delta}{3} \right)^{2} \leq 1 + \delta$ for $0 \leq \delta \leq 1$, this also means that when $e^{-\sqrt{\log n}} \leq p \leq \frac{1}{2}$, w.h.p.\ there is no induced cluster graph of size at least $(1+\delta)\frac{2n\log d}{d}$ since
$$
    \left(1+\frac{\delta}{3}\right)2\log_{1/\beta}(n) \le \left(1 + \frac{\delta}{3} \right)^{2}\frac{2n\log d}{d} \leq (1+\delta)\frac{2n\log d}{d}.
$$
This gives the portion of part~(b) with $p \geq e^{-\sqrt{\log n}}$.

Now, let $s = \left(1+\frac{\delta}{3}\right)2\log_{1/\beta}(n)$, let $S \subseteq [n]$ have size $|S| = s$. We bound the probability that $S$ induces a cluster graph in $\Gnp$. Note that we may uniquely identify a disjoint union of cliques on vertex set $S$ with a partition of $S$ into disjoint nonempty subsets. Let $\mathcal{P}_{S}$ be the set of all partitions of $S$, and consider some $P \in \mathcal{P}_{S}$ so that $P$ has $m$ parts of sizes $a_{1} \leq a_{2} \leq \cdots \leq a_{m}$ with $\sum_{i=1}^{m}a_{i} = s$. The probability that $S$ induces precisely the cliques prescribed by $P$ is 
	$$
		p^{\sum_{i=1}^{m}\binom{a_{i}}{2}}(1-p)^{\binom{s}{2}-\sum_{i=1}^{m}\binom{a_{i}}{2}} \leq \beta^{\binom{s}{2}}.
	$$
Crudely, we have that $|\mathcal{P}_{S}| \leq s^{s}$. There are at most $\binom{n}{s} \leq \left(\frac{ne}{s} \right)^{s}$ choices for a set $S$ of size $s$, and so
	\begin{align*}
		\prob(\Gnp \text{ has an induced cluster graph of order } & s ) \leq \left(\frac{ne}{s} \right)^{s} \cdot s^{s} \cdot \beta^{\binom{s}{2}} \\
		&=\exp\left\{s\log n + s -\frac{s^{2}}{2}\log(1/\beta)+ \frac{s}{2}\log(1/\beta)\right\}\\
		&=\exp\left\{s \left(\log n - \frac{s\log(1/\beta)}{2}+ O(1) \right) \right\}\\
		&=\exp\left\{s\left(-\frac{\delta}{3}\log n+ O(1) \right) \right\}\\
        		&=\exp\left\{-s\left(\frac{(\log n)^{2/3}}{3} + O(1)\right)\right\} = o(1).
	\end{align*}
Thus there is no set $S$ of size $s$ inducing a cluster graph in $\Gnp$ w.h.p. This implies that w.h.p.\ there is no such set of size larger than $s$ (else we could find one of size exactly $s$ by removing vertices).

Now suppose $p \leq e^{-\sqrt{\log n}}$, so that $\log(1/p) \geq \sqrt{\log n}$. This is the remaining range of $p$ of part~(b); in particular, $p = o(1)$ and $d = n^{\Omega(1)}$. Let $s = (1+\delta)\frac{2n\log d}{d}$, and note that $sp \geq 2(1+\delta)\log d \geq 2\log(np)$. As before, it suffices to show that w.h.p.\ $\Gnp$ has no induced cluster graph of order exactly $s$. The proof for this case is similar to the previous one, but here we will rely on the fact that w.h.p., $\omega(\Gnp) \leq \frac{2\log(np)}{\log(1/p)} + 4$ by \cref{lem:clique_number}. Since we aim for a statement that holds w.h.p., in our first moment computation we may focus solely on partitions with all parts of size at most $\frac{2\log(np)}{\log(1/p)} + 4$. 

Let $S \subseteq [n]$ have size $s$, and write $t$ for the number of edges induced by $S$. If $S$ induces a cluster graph with all clusters of size at most $\frac{2\log(np)}{\log(1/p)} + 4$, then clearly $t \leq s\left(\frac{\log(np)}{\log(1/p)} + \frac{3}{2}\right) =: T = T(s)$, as all vertices have degree at most $\frac{2 \log (np)}{\log(1/p)} + 3$ in such a graph. The probability that there exists a set $S$ of size $s$ inducing at most $T$ edges is at most 
	\begin{eqnarray}\label{eq:sparse_bound}
		\sum_{t=0}^{T}\binom{n}{s}\binom{\binom{s}{2}}{t}p^{t}(1-p)^{\binom{s}{2}-t} &\leq&\binom{n}{s}e^{-\binom{s}{2}p}\sum_{t=0}^{T}\left(\frac{s^{2}ep}{2t(1-p)} \right)^{t}\nonumber\\
		&\leq&\binom{n}{s}e^{-\binom{s}{2}p}\sum_{t=0}^{T}\left(\frac{3s^{2}p}{t} \right)^{t},
	\end{eqnarray}
where we use that $1-p > 1/2$ (for $n$ sufficiently large) and $e < 3$ in the second line. 

We now focus on bounding the sum in \eqref{eq:sparse_bound}. First, note that for $p \leq e^{-\sqrt{\log n}}$, we have 
\begin{equation}\label{eq:T_bound}
    T  = s \left( \frac{\log(np)}{\log(1/p)} + \frac{3}{2} \right) \leq s\left(\frac{ \log n }{\sqrt{\log n}} + \frac{3}{2}\right) \leq 2s\sqrt{\log n}.
\end{equation}
Now, observe that for any $t =0,1,\dots, T-1$, the ratio between the $(t+1)$-st term and the $t$-th term of the sum in \eqref{eq:sparse_bound} is
    $$
        \frac {3s^2p}{t+1} \left( \frac {t}{t+1} \right)^t \ge \frac {3s^2p}{e(t+1)} \geq \frac{3s^{2}p}{eT} = \Omega(\sqrt{\log n}),
    $$
where the final equality holds because $T = O(s\sqrt{\log n})$ by \eqref{eq:T_bound} and $s^{2}p = \Omega(s \log n)$. This implies the sum in \eqref{eq:sparse_bound} is asymptotic to its last term $\left(\frac{3s^{2}p}{T} \right)^{T}$. This term is increasing in $T$ as long as $T \leq 3s^{2}p$, and thus
    \begin{eqnarray*}
        \sum_{t=0}^{T}\left(\frac{3s^{2}p}{t} \right)^{t}&=&(1+o(1))\left(\frac{3s^{2}p}{T} \right)^{T}\\
        &\leq& (1+o(1))\left(\frac{3sp}{2\sqrt{\log n}}\right)^{2s\sqrt{\log n}}\\
        &=&\exp\left\{O(s\sqrt{\log n}\log \log n) \right\},
    \end{eqnarray*}
where in the last line we used the fact that $sp = O(\log n)$. Returning now to \eqref{eq:sparse_bound}, the probability that there exists a set $S$ of size $s$ inducing at most $T$ edges is at most
	\begin{eqnarray*}
		\binom{n}{s}e^{-\binom{s}{2}p}\exp\left\{O(s\sqrt{\log n}\log \log n) \right\} &\leq& \left(\frac{ne}{s} \right)^{s}\exp\left\{-\frac{s^{2}p}{2} + O(s\sqrt{\log n}\log\log n)\right\}\\
		&=&\exp\left\{s\left(\log \left( \frac{n}{s} \right) - \frac{sp}{2} + O(\sqrt{\log n}\log\log n)\right)\right\}\\
		&\leq&\exp\left\{s\left(-\delta\log d + O(\sqrt{\log n}\log \log n) \right) \right\}\\
		&\leq&\exp\left\{s\left(-\Omega(\delta\log n) + O(\sqrt{\log n}\log \log n) \right) \right\},
	\end{eqnarray*}
where the third line uses $\log\left(\frac{n}{s}\right) = \log(d) + O(\log\log n)$ and $\frac{sp}{2} \geq \frac{sd}{2n} = (1+\delta)\log d$, and the last uses $d = n^{\Omega(1)}$. Since $\delta = (\log n)^{-1/3}$ the last line is $o(1)$. This completes the proof. 
\end{proof}

\section{Upper Bounds for Diameter at Least $4$}\label{sec:big_diam_upper_bound}

We use a constructive approach to prove the upper bound when $n^{1/(2k+1) + \vep} \leq d \leq n^{1/(2k-1)-\vep}$ for $k \geq 2$, which we outline now. Recall that here we have $D = \textup{Diam}(\Gnp) \in \{2k, 2k+1\}$ w.h.p. Our first task is to show that w.h.p., for all sets $S \subseteq [n]$ of size $|S| \geq \frac{12n\log(d^{k})}{d^{k}}$, there exists a subset $\{v_{0},v_{1},v_{2},\dots,v_{\ell}\} \subseteq S$ such that the following properties hold: 
	\begin{enumerate}[label=(\roman*)]
		\item $\ell = \omega(1)$, 
		\item there is a path $P_{i}$ of length $k$ from $v_{0}$ to $v_{i}$ for each $i \in [\ell]$, and
		\item $V(P_{i}) \cap V(P_{j}) = \{v_{0}\}$ for all $i \neq j$.
	\end{enumerate}
We call the graph formed by the union of the $P_{i}$'s a $(k,\ell)$-\textit{spider}. Vertex $v_{0}$ is the \textit{head} of the spider and $v_{1},v_{2},\dots,v_{\ell}$ are the \textit{feet}. The $(k,\ell)$-spider provides $\binom{\ell}{2}$ candidate paths of length $2k \leq D$ which go through three vertices of $S$---simply take the union of $P_{i}$ and $P_{j}$ for any $i \neq j$. To show that at least one candidate path is in fact a geodesic, we use a density argument to show that w.h.p., $d_G(v_{i}, v_{j})$ must be at least $2k$ for some pair $i \neq j$. 

We break our argument into four lemmas. The first, \cref{lem:expansion}, is a utility expansion result which we use in the construction of the spiders. In \cref{lem:spiders} we show that w.h.p.\ all sufficiently large sets contain a $(k,\ell)$-spider, where $\ell = \log(d^{k})$. \cref{lem:spider_main_lemma} is a deterministic result which shows that the graph $H$ formed by connecting all pairs of feet in a $(k,\ell)$-spider with paths of length at most $2k-1$ must contain a subgraph $H'$ on $O(\ell^{2})$ vertices with density
$$
	\frac{|E(H')|}{|V(H')|} \geq (1-o(1))\frac{2k-1}{2k-2}
$$ 
if $\ell = \omega(1)$. On the other hand, w.h.p.\ $\Gnp$ does not contain any small subgraph with density this high when $d \leq n^{1/(2k-1)-\vep}$, a fact we prove via a simple first moment computation in \cref{lem:density}. 

We remark that \cref{lem:spiders} (which shows we can find a $(k,\ell)$-spider in all large sets) is the only place we require sets to be sufficiently large; in particular we show $|S| \geq \frac{12n \log(d^{k})}{d^{k}}$ is sufficient. From the proof it is clear the constant $12$ can be improved, but not enough to match the lower bound on $\gp(\Gnp)$. For clarity of exposition we left some slack.

The proof of \cref{lem:spiders} uses the following technique. Given a set $S$ of size $s = \frac{12n\log(d^{k})}{d^{k}}$, we split $S$ in half by defining $S_{-}$ to be the $\frac{s}{2}$ vertices in $S$ with smallest labels, and defining $S_{+} := S \setminus S_{-}$\footnote{For the proofs of \cref{lem:expansion} and \cref{lem:spiders}, whenever we take an explicit set of size $s = \frac{12n\log(d^{k})}{d^{k}}$, we mean a set of size $\left\lfloor \frac{12n\log(d^{k})}{d^{k}} \right\rfloor$; similarly, when we split such a set, $S_{-}$ has size $\lfloor s/2 \rfloor$. The conclusion of \cref{lem:spiders} still holds as stated, without the floor, since any set of size at least $\frac{12n\log(d^{k})}{d^{k}}$ contains a subset of size $\left\lfloor \frac{12n\log(d^{k})}{d^{k}} \right\rfloor$. The conclusion of \cref{lem:expansion} is not affected, as it already carries a $(1+o(1))$ factor.}. We then reveal the vertices at distance $k-1$ from $S_{-}$ in the subgraph of $\Gnp$ induced by $[n] \setminus S_{+}$, the idea being to reserve the randomness corresponding to edges touching $S_{+}$ for later. \cref{lem:expansion} guarantees that $S_{-}$ expands as we would expect in this subgraph, and in particular that there are approximately $\frac{sd^{k-1}}{2} = \frac{6n\log(d^{k})}{d}$ vertices at distance $k-1$ from $S_{-}$.  

We introduce some notation to state the expansion result \cref{lem:expansion} properly. For a set $R \subseteq [n]$, we let $\mathcal{G}(n,p;R)$ be the subgraph of $\Gnp$ induced by vertices in $R$. Given sets $S \subseteq R \subseteq [n]$ and integer $j \geq 0$, we write 
$$
	N_{j}(S;R) := \{v \in R\,:\,d_G(v,S) \leq j \text{ in }\mathcal{G}(n,p;R)\}
$$
and
$$
	V_{j}(S;R) := \{v \in R\,:\,d_G(v,S) = j \text{ in }\mathcal{G}(n,p;R)\}.
$$
We have the following. 

\begin{lemma}\label{lem:expansion}
	Let $k \geq 2$ be an integer, let $\vep > 0$ be an arbitrarily small constant, and suppose that $d = (n-1)p$ satisfies $n^{\vep} \leq d \leq n^{1/k - \vep}$. Then, the following holds w.h.p.: for any set $S$ of size $\frac{12n\log(d^{k})}{d^{k}}$, we have
	$$
		|V_{k-1}(S_{-}\,;\,[n] \setminus S_{+})| = (1+o(1))\frac{d^{k-1}|S|}{2} = (1+o(1))\frac{6n\log(d^{k})}{d}.
	$$
\end{lemma}

Since the proof of \cref{lem:expansion} is standard but quite technical, we defer it to the appendix. We now show that w.h.p., all sufficiently large sets of vertices in $\Gnp$ contain a $(k,\ell)$-spider with $\ell = \log(d^{k})$.

\begin{lemma}\label{lem:spiders}
	Let $k \geq 2$ be an integer, let $\vep > 0$ be an arbitrarily small constant, and suppose that $d = d(n) = (n-1)p$ satisfies $n^{\vep} \le d \leq n^{1/k - \vep}$. Then, the following holds w.h.p.: for every set $S$ of size $|S| \geq \frac{12n\log(d^{k})}{d^{k}}$, there exists a $(k,\log(d^{k}))$-spider with head and all feet in $S$.
\end{lemma}

We remark that Lemmas \ref{lem:expansion} and \ref{lem:spiders} have slightly more general hypotheses than what we need for our main result. For simplicity, we state them in this way, but will only apply them to $n^{1/(2k+1) +\vep} \leq d \leq n^{1/(2k-1) - \vep}$.

\begin{proof}[Proof of \cref{lem:spiders}]
	It suffices to prove the result for sets of size exactly $s = \frac{12n\log(d^{k})}{d^{k}}$, since for larger sets we can simply take an arbitrary subset of size $\frac{12n\log(d^{k})}{d^{k}}$ and apply the result.
	
	For a given $S$ of size $s$, we will analyze a greedy procedure to build a spider with head at any $v \in S_{+}$ and feet in $S_{-}$. To start, reveal the neighbourhood of $S_{-}$ in $\mathcal{G}(n,p\,;\,[n] \setminus S_{+})$ out to $V_{k-1}:=V_{k-1}(S_{-}\,;\,[n]\setminus S_{+})$, and condition on the outcome. Note that no edges incident with $S_{+}$ are revealed at this step. We need to assume two w.h.p.\ events hold for our analysis: first, that $|V_{k-1}| = (1+o(1))\frac{6n\log(d^{k})}{d}$ (which holds w.h.p.\ for all $S$ simultaneously by \cref{lem:expansion}); second, that the maximum degree of all vertices revealed so far is $(1+o(1))d$ (this holds globally w.h.p.\ on $\mathcal{G}(n,p)$ for our range of $d$, and thus obviously holds w.h.p.\ for every subgraph $\mathcal{G}(S_{-}\,;\,[n] \setminus S_{+})$). Let $\mathcal{E}_{S}$ denote the intersection of these events.
	
	Let $v \in S_{+}$. Take a uniformly random permutation of the vertices of $V_{k-1}$ and reveal the edges from $v$ to the vertices in $V_{k-1}$ one-by-one in the order prescribed by the permutation. We will greedily attempt to build a $(k,\log(d^{k}))$-spider with head at $v$ and feet in $S_{-}$ from this process. The first edge we find from $v$ to some $w \in V_{k-1}$ gives the first leg of the spider (simply follow a path of length $k$ from $v$ to $S_{-}$ through $w$). Suppose that after $t$ steps in the process we have found a $(k,\ell)$-spider for some $\ell \leq \log(d^{k})$, with feet at vertices $v_{1}, v_{2},\dots,v_{\ell} \in S_{-}$. We can extend to a $(k,\ell+1)$-spider in step $t+1$ if (i) there is an edge from $v$ to the $(t+1)$st vertex in the ordering of $V_{k-1}$, and (ii) this vertex is not in $N_{k-1}(\{v_{1},\dots,v_{\ell}\}\,;\,[n] \setminus S_{+})$.
    
    Note that $|N_{k-1}(\{v_{1},\dots,v_{\ell}\}\,;\,[n] \setminus S_{+})| \leq (1+o(1))d^{k-1}\ell$, since the maximum degree is at most $(1+o(1))d$ on the event $\mathcal{E}_{S}$. Thus the probability of adding a leg to the spider at step $t+1$, given that there are $\ell$ previous legs, is at least 
	\begin{equation}\label{eq:leg_prob}
		\frac{d}{n}\cdot\frac{|V_{k-1}|- t-(1+o(1))d^{k-1}\ell}{|V_{k-1}|-t} = \frac{d}{n} \cdot \left(1 - \frac{(1+o(1))d^{k-1}\ell}{|V_{k-1}|-t}\right).
	\end{equation}
	Suppose we truncate the process to stop at $t = |V_{k-1}| - d^{k-1} (\log(d^{k}))^{2}$. Then we have
    $$
        t = |V_{k-1}| \left(1 - \frac{d^{k-1} (\log(d^{k}))^{2}}{(1+o(1)) 6n\log(d^{k}) / d} \right) = |V_{k-1}| \left(1 - \frac{d^{k}\log(d^{k})}{(1+o(1)) 6n}\right) = (1+o(1))|V_{k-1}|
    $$
    since $d^{k}\log(d^{k}) = O(n^{1 - k\vep}\log n) = o(n).$ For as long as $\ell < \log(d^{k})$ during this truncated process, the right-hand side of \eqref{eq:leg_prob} is $(1+o(1))\frac{d}{n}$. Thus the number of legs we find stochastically dominates a random variable $\min\{\log(d^{k}), Y\}$, where $Y \sim \textrm{Bin}((1+o(1))|V_{k-1}|, (1+o(1))\frac{d}{n})$. Note that $\E[Y] = (1+o(1))|V_{k-1}| \cdot \frac{d}{n} = (1+o(1))6\log(d^{k})$, so that $\log(d^{k}) = (1+o(1))\E[Y]/6$. By the Chernoff bound~\eqref{chern2}, applied with $t = (1+o(1))\frac{5\E[Y]}{6}$, assuming that $\mathcal{E}_{S}$ holds, the probability that we find fewer than $\log(d^{k})$ legs at $v$ is at most
	\begin{eqnarray*}
		\prob(Y <  \log(d^{k}) )&\leq& \prob(Y \leq \E[Y] - t )\\
		&\leq& \exp\left\{-\frac{t^{2}}{2\E[Y]} \right\}\\
		&\leq& \exp\left\{-(1+o(1))\frac{25\log(d^{k})}{12} \right\} \leq \exp\{-2.05\log(d^{k})\}.
	\end{eqnarray*}
	Conditioned on $\mathcal{G}(n,p\,;\,[n] \setminus S_{+})$, the greedy process is independent for each $v \in S_{+}$. Thus the probability that we do not find a $(k,\log(d^{k}))$ spider at any $v \in S_{+}$ (assuming $\mathcal{E}_{S}$ holds) is at most 
$$
	e^{-\frac{2.05s\log(d^{k})}{2}}=e^{-1.025s\log(d^{k})}.
$$
Thus, letting $\mathcal{E}:= \bigcap_{S,|S| = s}\mathcal{E}_{S}$, we have 
\begin{eqnarray*}
	\prob(\exists\,S\text{ without a }(k,\log(d^{k}))\text{-spider}) &\leq& \prob(\mathcal{E}^{C}) + \binom{n}{s}e^{-1.025s\log(d^{k})}\\
	&\leq& o(1) + \left( \frac {ed^{k}}{12 \log d^k} \right)^s e^{-1.025s\log(d^{k})} \\
	&=& o(1) + \exp\{(1+o(1))s\log(d^{k}) - 1.025s\log(d^{k}) \} = o(1),
\end{eqnarray*}
which finishes the proof of the lemma.
\end{proof}

Now we come to the main technical lemma of the paper, which shows that connecting all pairs of feet of a $(k,\ell)$-spider with (possibly intersecting) paths of length at most $2k-1$ forces a subgraph with density at least $(1-o(1))\frac{2k-1}{2k-2}$. It is helpful to keep in mind here that there are actually at least two ways to add short paths to the spider which are asymptotically as ``sparse'' as possible. One is simply to connect each pair by a path of length $2k-1$ whose internal vertices are disjoint from the rest of the graph, i.e., they only appear on that path. This results in density
$$
	\frac{\ell k + \binom{\ell}{2}(2k-1)}{\ell k + 1 + \binom{\ell}{2}(2k-2)} = (1-O(\ell^{-1}))\frac{2k-1}{2k-2}.
$$
The other is to add a single ``apex'' vertex and connect it to each foot with an internally vertex-disjoint path of length $k-1$. This yields density
$$
	\frac{\ell k + \ell(k-1)}{\ell k + 2 + \ell(k-2)} = \frac{\ell(2k-1)}{\ell(2k-2) + 2} = (1-O(\ell^{-1}))\frac{2k-1}{2k-2}.
$$
Showing that no other way of connecting the feet beats either of these extremal cases is the main challenge of the proof, and requires analysis of two different cases. In the end, we get a slightly weaker error term ($O(\ell^{-1/3})$ instead of $O(\ell^{-1})$), but this is unimportant as we only require precision up to a $(1-o(1))$ multiplicative factor. 

\begin{lemma}\label{lem:spider_main_lemma}
	Let $H$ be a graph containing a $(k,\ell)$-spider $S$ with feet $v_{1},v_{2},\dots,v_{\ell}$ such that $d_H(v_{i},v_{j}) \leq 2k-1$ for all pairs $1 \le i < j \le \ell$. Then $H$ contains a subgraph $H'$ on $O(\ell^{2})$ vertices with density 
	$$
		\frac{|E(H')|}{|V(H')|} \geq (1 - O(\ell^{-1/3}) )\frac{2k-1}{2k-2}.
	$$
\end{lemma}

\begin{proof}
	For each $1 \leq i < j \leq \ell$, let $P_{i,j}$ be a shortest path between $v_{i}$ and $v_{j}$ in $H$. Since we only need to show that a subgraph of $H$ is dense, we may assume that $H$ is composed of only $S$ and the paths $P_{i,j}$. Since the spider itself has $O(\ell)$ vertices and each path $P_{i,j}$ has $O(1)$ vertices, we clearly have $|V(H)| = O(\ell^{2})$ after making this assumption. 
	
	Consider the lexicographic (lex) order on paths $P_{i,j}$, i.e., $P_{i,j} \leq P_{i',j'}$ if and only if $i < i'$ or $i=i'$ and $j \leq j'$. Our plan is to reveal the paths one at a time in lex order as follows. Define $H_{0} = S$. For $t \geq 1$, let $P_{t}$ be the path $P$ with smallest lex index such that $P$ is not fully contained in $H_{t-1}$, if such a path exists. Then set $H_{t} = H_{t-1} \cup P_{t}$, and let
	$$
		X_{t} = |V(H_{t}) \setminus V(H_{t-1})| \qquad \text{ and } \qquad Y_{t} = |E(H_{t}) \setminus E(H_{t-1})|
	$$
	be the number of vertices and, respectively, edges that are added to $H_{t-1}$ to form $H_t$. The process terminates at the first time $T \leq \binom{\ell}{2}$ when $H_{T} = H$. 
    
    We claim that for any $1 \leq t \leq T$ we have $Y_{t} \geq X_{t} + 1$. To see this, observe that the new portions of the path $P_{t}$ can be decomposed into \textit{segments} relative to $H_{t-1}$, where a segment is a subpath $w_{0}e_{1}w_{1} \cdots w_{r-1}e_{r}w_{r}$ of $P_{t}$ such that $w_{0},w_{r} \in V(H_{t-1})$ and $w_{i} \not\in V(H_{t-1})$ for $1 \leq i \leq r-1$ and $e_{i} \not\in E(H_{t-1})$ for $1 \leq i \leq r$. (Note this decomposition is always possible since the endpoints of $P_{t}$ are in $V(S) \subseteq V(H_{t-1})$ by construction.) For each segment of $P_{t}$ relative to $H_{t-1}$, we add exactly one more edge than vertex at step $t$. Thus we have
	\begin{equation}\label{eq:segment_ineq}
		Y_{t} - X_{t} = \#\text{segments of }P_{t}\text{ relative to }H_{t-1}.
	\end{equation}
	Since $P_{t}$ always has at least one segment relative to $H_{t-1}$, we have $Y_{t} \geq X_{t}+1$. Furthermore, we have $0 \leq X_{t} \leq 2k-2$ and $1 \leq Y_{t} \leq 2k-1$.
	
	Since $S = H_{0} \subset H_{1} \subset \cdots \subset H_{T} = H$, we have that
	$$
		|V(H)| = |V(H_{0})| + \sum_{t=1}^{T}|V(H_{t}) \setminus V(H_{t-1})| = \ell k + 1 + \sum_{t=1}^{T}X_{t}
	$$
	and 
	$$
		|E(H)| = |E(H_{0})| + \sum_{t=1}^{T}|E(H_{t}) \setminus E(H_{t-1})| = \ell k + \sum_{t=1}^{T}Y_{t}.
	$$
	Now, letting $X := \sum_{t=1}^{T}X_{t}$, we have
	\begin{equation}\label{eq:density_bound}
		\frac{|E(H)|}{|V(H)|} = \frac{\ell k + \sum_{t=1}^{T}Y_{t}}{\ell k + 1 + \sum_{t=1}^{T}X_{t}} \geq \frac{\ell k + \sum_{t=1}^{T}(X_{t}+1)}{\ell k + 1 + \sum_{t=1}^{T}X_{t}} = \frac{\ell k + T + X}{\ell k + 1 + X}
	\end{equation}
	where we use $Y_{t} \geq X_{t}+1$ for the inequality. 

	We need to consider two cases for the number of steps $T$; setting the cutoff at $\ell^{4/3}$ optimizes the error term. Suppose first that this process runs for $T \geq \ell^{4/3}$ steps. The ratio on the right-hand side of \eqref{eq:density_bound} is non-increasing in $X$. Thus, since, $X \leq T(2k-2)$, we get that
	\begin{eqnarray*}
		\frac{|E(H)|}{|V(H)|} &\geq& \frac{\ell k + T \cdot (2k-1)}{\ell k + 1 + T \cdot (2k-2)}\\
		&=& \frac{2k-1}{2k-2} \cdot \frac{1 + O(\ell/T)}{1 + O(\ell/T)}\\
		&=& \frac{2k-1}{2k-2} \cdot (1 - O(\ell^{-1/3})).
	\end{eqnarray*}
	Thus in this case $H$ itself has the desired density: fix $H'=H$.

	Now, suppose that $T < \ell^{4/3}$. For this case, we will prove two claims:	
		\begin{enumerate}[label=(\roman*)]
			\item There exists some vertex $v$ in $H$ such that $v$ is within distance $k-1$ of at least $\ell' = \Omega(\ell^{1/3})$ feet of $S$, and
			\item The subgraph $H'$ consisting of $v$, the spider restricted to the vertices close to $v$, and the shortest paths from $v$ to these feet has density $\frac{|E(H')|}{|V(H')|} \geq (1-O(\ell'^{-1}))\frac{2k-1}{2k-2}$.
		\end{enumerate}
	
	Establishing these will finish the proof. We start with (i). For each $v \in V(H)$, let $A_{v}$ be the set of feet vertices $v_{i}$ such that $d_G(v,v_{i}) \leq k-1$. Let $a = \max_{v}|A_{v}|$. Consider any pair of feet vertices $v_{i},v_{j}$. If $d_G(v_{i},v_{j}) < 2k-1$, then there is some vertex $v$ on $P_{i,j}$ such that $v_{i},v_{j} \in A_{v}$. If $d_G(v_{i},v_{j}) = 2k-1$, then there is an edge $vw$ on $P_{i,j}$ so that $v_{i} \in A_{v}$ and $v_{j} \in A_{w}$. Thus, we get that
	\begin{eqnarray*}
		\binom{\ell}{2} &\leq& \sum_{\{i,j\}}\left(\sum_{v \in V(H)}\unit_{v_{i} \in A_{v}}\unit_{v_{j} \in A_{v}} + \sum_{vw \in E(H)}(\unit_{v_{i} \in A_{v}}\unit_{v_{j} \in A_{w}} + \unit_{v_{i} \in A_{w}}\unit_{v_{j} \in A_{v}})\right)\\
		&=&\sum_{v \in V(H)}\sum_{\{i,j\}}\unit_{v_{i} \in A_{v}}\unit_{v_{j} \in A_{v}} + \sum_{vw \in E(H)}\sum_{\{i,j\}}(\unit_{v_{i} \in A_{v}}\unit_{v_{j} \in A_{w}} + \unit_{v_{i} \in A_{w}}\unit_{v_{j} \in A_{v}})\\
		&\leq& \sum_{v \in V(H)}|A_{v}|^{2} + \sum_{vw \in E(H)}2|A_{v}| \cdot |A_{w}|\\
		&\leq& a^{2}(|V(H)| + 2|E(H)|).
	\end{eqnarray*}
	Since $T < \ell^{4/3}$, and at any step of the revealing process we add at most $2k-2$ vertices and $2k-1$ edges, we have $|V(H)| + |E(H)| = O(\ell^{4/3})$. It follows from this and the above that $a^{2} = \Omega(\ell^{2/3})$, and hence $a = \Omega(\ell^{1/3})$. Thus there exists some vertex $v$ with $|A_{v}| = \Omega(\ell^{1/3}) = \omega(1)$ as desired.	
		
	Now, for (ii), let us fix any vertex $v \in V(H)$ that has at least $\ell' = \Omega(\ell^{1/3})$ feet at distance at most $k-1$. Without loss of generality, suppose $v$ is within distance $k-1$ of feet $v_{1},v_{2},\dots,v_{\ell'}$. Consider a breadth-first search tree in $H$ rooted at $v$, and for each $1 \leq i \leq \ell'$ define $P_{v,i}'$ to be the path from $v$ to $v_{i}$ in this tree. Note in particular that $P_{v,i}'$ is a shortest path from $v$ to $v_{i}$ for each $i$, and so has length at most $k-1$. Moreover, $B:=\bigcup_{i=1}^{\ell'}P_{v,i}'$ is a tree, since it is a connected subgraph of the BFS tree. Let $S'$ be the $(k,\ell')$-spider contained in $S$ defined by $v_{1},v_{2},\dots,v_{\ell'}$, and define $H' := S' \cup B$.

Let $F$ be the graph with vertex set $V(S')\cap V(B)$ and edge set $E(S')\cap E(B)$, and let $c$ be its number of connected components, including isolated vertices. No component of $F$ contains two distinct feet. Indeed, a path in $F$ joining two feet would be their unique path in $S'$, of length $2k$. It would also be their unique path in $B$. However, their distance in $B$ is at most $2k-2$, since each is at distance at most $k-1$ from $v$. This is a contradiction. Hence $c\geq\ell'$.

Since $S'$ and $B$ are trees and $F$ is a forest, inclusion--exclusion gives
\begin{eqnarray*}
    |E(H')|-|V(H')|
    &=&
    (|E(S')|-|V(S')|)
    +(|E(B)|-|V(B)|)
    -(|E(F)|-|V(F)|)\\
    &=& c-2
    ~\geq~ \ell'-2.
\end{eqnarray*}
Moreover, $|V(B)|\leq 1+(k-1)\ell'$ and $|V(F)|\geq\ell'$, so
\[
    |V(H')|
    \leq k\ell'+1+(k-1)\ell'+1-\ell'
    =(2k-2)\ell'+2.
\]
Therefore, for $\ell'\geq2$,
\[
    \frac{|E(H')|}{|V(H')|}
    \geq 1+\frac{\ell'-2}{(2k-2)\ell'+2}
    =\frac{(2k-1)\ell'}{(2k-2)\ell'+2}
    =\left(1-O(\ell'^{-1})\right)
      \frac{2k-1}{2k-2}.
\]
Since $\ell'=\Omega(\ell^{1/3})$, this proves the required bound and completes the proof.
\end{proof}

\begin{lemma}\label{lem:density}
	Let $k \geq 2$ be an integer, let $\vep>0$ be an arbitrary small constant, and suppose that $d=(n-1)p$ satisfies $d \leq n^{\frac{1}{2k-1} - \vep}$. Let $\delta = \delta(n)>0$ tend to $0$ as $n \to \infty$ arbitrarily slowly. Then, w.h.p.\ $\Gnp$ contains no subgraph $H$ on at most $\log^{3}n$ vertices with $\frac{|E(H)|}{|V(H)|} \geq (1-\delta)\frac{2k-1}{2k-2}$.
\end{lemma}

\begin{proof}
	We show that the following property holds w.h.p.: for every $2 \leq r \leq \log^{3}n$, $\Gnp$ contains no subgraph on $r$ vertices (not necessarily induced) with exactly $s(r)$ edges, where $s(r)$ is the smallest integer satisfying $s(r) \geq (1-\delta)\frac{2k-1}{2k-2}r$. By the union bound, the probability that $\Gnp$ contains such a subgraph for some $r \leq \log^{3}n$ is at most 
	\begin{align*}
		\sum_{r = 1}^{\log^{3}n} & \binom{n}{r}\binom{\binom{r}{2}}{s(r)}\left(\frac{d}{n-1}\right)^{s(r)} ~=~ \sum_{r = 1}^{\log^{3}n}\binom{n}{r}\binom{\binom{r}{2}}{s(r)}\left(\frac{d}{n}\right)^{s(r)}\left(1+\frac{1}{n-1}\right)^{s(r)}\\
        &\leq \sum_{r=1}^{\log^{3}n}n^{r}r^{2s(r)}\left(n^{\frac{2k-2}{2k-1}+\vep} \right)^{-s(r)} \exp \left(\frac{s(r)}{n-1}\right) \\
		&= \sum_{r=1}^{\log^{3}n}\exp\left\{-\left(s(r) \cdot \left(\frac{2k-2}{2k-1}+\vep \right) - r \right)\log n + O(r \log r) \right\}\\
		&\leq \sum_{r=1}^{\log^{3}n}\exp\left\{-\left((1-\delta)\cdot\frac{2k-1}{2k-2}\cdot\left(\frac{2k-2}{2k-1}+\vep \right) - 1 \right)r \log n + O(r \log r) \right\}\\
		&=\sum_{r=1}^{\log^{3}n}\exp\left\{-\left((1-\delta)\vep \cdot\frac{2k-1}{2k-2} - \delta \right)r\log n + O(r\log r) \right\}\\
		&\leq\sum_{r=1}^{\log^{3}n}\exp\left\{-\vep\frac{2k-1}{2k-2}r \cdot (\log n - O(\delta\log n) - O(\log \log n)) \right\}\\
		&=\sum_{r=1}^{\log^{3}n}\exp\left\{-(1+o(1))\vep\frac{2k-1}{2k-2}r\log n \right\} = o(1).
	\end{align*}
	This finishes the proof of the lemma. 
\end{proof}

To tie things up, we show how the preceding results imply the upper bound for case (c) of \cref{thm:main_theorem}.

\begin{proof}[Proof of \cref{thm:main_theorem}, (c)]
	Suppose that $n^{1/(2k+1) +\vep} \leq d \leq n^{1/(2k-1)-\vep}$ for some $\vep > 0$ and integer $k \geq 2$. Since we aim for a statement that holds w.h.p., we may assume that the property stated in \cref{lem:spiders} holds deterministically for $\Gnp$, and additionally that \cref{lem:density} holds deterministically with $\delta = \delta(n) = \log^{-1/4}n \to 0$ as $n \to \infty$. 
	
	Let $S \subseteq [n]$ have size at least $\frac{12n\log(d^{k})}{d^{k}}$. By \cref{lem:spiders}, there is a $(k,\log(d^{k}))$-spider with head and all feet in $S$. If $S$ is in general position, then all feet of this spider are at pairwise distance at most $2k-1$. (Indeed, any two feet are joined through the head by a path of length $2k$. If their distance were $2k$, this path would be a geodesic containing three vertices of $S$.) By \cref{lem:spider_main_lemma}, this would imply that $\Gnp$ contains a subgraph on $O(\log^{2} (d^{k})) = O(\log^{2}n) < \log^3 n$ vertices with density at least $(1-O(\log^{-1/3}n))\frac{2k-1}{2k-2} > (1-\log^{-1/4}n)\frac{2k-1}{2k-2}$. But $\Gnp$ contains no such subgraph by \cref{lem:density} (with our choice of $\delta = \log^{-1/4}n$). Thus $S$ is not in general position. Since this holds for any $S$ with $|S| \geq \frac{12n\log(d^{k})}{d^{k}}$, we conclude that w.h.p.\ $\gp(\Gnp) \leq \frac{12n\log(d^{k})}{d^{k}}$ and the proof of the upper bound in part~(c) is finished.
\end{proof}

\section{Lower Bounds for Diameter at Least $4$}\label{sec:big_diam_lower_bound}

In this section we prove the lower bound in part~(c) of \cref{thm:main_theorem}. By \cref{lem:b_independent}, it suffices to find a large $\lfloor D/2 \rfloor$-independent set in $\Gnp$, where $D = \textup{Diam}(\Gnp)$. 

\begin{theorem}\label{thm:b_ind_greedy}
	Let $\vep > 0$ be an arbitrarily small constant and suppose that $n^{1/(2k+1)+\vep} \leq d \leq n^{1/(2k-1)-\vep}$ for some integer $k \geq 2$. Let $\delta = \delta(n) = \frac{8\log\log(d^{k})}{\log(d^{k})}=o(1)$. Then w.h.p., 
	$$
	\alpha_{\lfloor D/2 \rfloor}(\Gnp) \geq (1-\delta) \frac{n\log (d^{k})}{d^{k}}, 
	$$
	where $D = \textup{Diam}(\Gnp)$.
\end{theorem}

\begin{proof}
	First, note that the assumptions on $d$ imply that $D \in \{2k,2k+1\}$ w.h.p.\ by \cref{lem:diameter}. Thus $\lfloor D/2 \rfloor = k$ w.h.p. Since we aim for a statement that holds w.h.p., it suffices to construct a $k$-independent set of the desired size.
	
	We use a simple greedy algorithm to construct a $k$-independent set which proceeds as follows: starting from an arbitrary singleton $S_{1} = \{v_{1}\}$, we build a growing sequence of sets $S_{1} \subset S_{2} \subset \cdots \subset S_{t} \subset \cdots$ by choosing at step $t+1$ a vertex $v_{t+1}$ with the property that $d_G(v_{t+1}, S_{t}) = \min \{ d_G(v_{t+1}, u) : u \in S_{t} \} > k$ and setting $S_{t+1} = S_{t} \cup \{v_{t+1}\}$. The algorithm terminates when no such vertex exists. The set $S_{t}$ is clearly $k$-independent for all $t$, and thus if the algorithm runs for $s$ steps before terminating w.h.p.\ we get the lower bound $\alpha_{\lfloor D/2 \rfloor}(\Gnp) = \alpha_{k}(\Gnp) \geq s$ w.h.p.
	
	Recall that $\delta = \delta(n) = \frac{8\log\log(d^{k})}{\log(d^{k})}=o(1)$ and let $s = \frac{(1-\delta)n\log(d^{k})}{d^{k}}$. We will show the following: w.h.p., for every subset of vertices $S \subseteq [n]$ of size at most $s$, there exists a vertex $v \in [n] \setminus S$ with $d_G(v, S) > k$. This implies that the algorithm runs for at least $s$ steps w.h.p. It is easy to see that it suffices to show this statement holds w.h.p.\ for sets of size exactly $s$, and indeed this is what we will show.
    
	For $S \subseteq [n]$ and $i \geq 0$, let 
	$$
		N_{i}(S) = \{v \in [n]\,:\,d_G(v,w) \leq i \text{ for some } w \in S\}
	$$ 
	and for $i \geq 1$ let
	$$
		V_{i}(S) = N_{i}(S) \setminus N_{i-1}(S).
	$$
	For $S \subseteq [n]$, let $X_{S} = |[n] \setminus N_{k}(S)|$ (so $X_{S}$ is the number of vertices at distance greater than $k$ from~$S$). We will show that w.h.p., $X_{S} > 0$ for all $S$ of size $s$.

    To begin, note that it is easy to show with the Chernoff bound \cref{chern3} that the maximum degree $\Delta = \Delta(n)$ of $\Gnp$ satisfies $\Delta = (1 + \eta)d$ w.h.p., where $\eta = O\left(\sqrt{\frac{\log d}{d}} \right) = o(1).$ It follows that w.h.p., for any $S$ of size $s$:
	\begin{eqnarray*}
		|N_{k-1}(S)| &\leq& s\sum_{i=0}^{k-1}\Delta^{i} \\
		&=& s\sum_{i=0}^{k-1}(1+\eta)^{i}d^{i} \\
		&\leq& (1+O(\eta))sd^{k-1} \nonumber \\
		&=& (1-\delta)(1+O(\eta))\frac{n\log(d^{k})}{d} \\
		&\le& (1-\delta/2)\frac{n\log(d^{k})}{d}. 
	\end{eqnarray*}
	Note the last inequality holds for $n$ sufficiently large since $\eta = O\left(\sqrt{\frac{\log d}{d}} \right) = o(\delta)$. Let $\mathcal{E}_{S}$ denote the event that $|N_{k-1}(S)| \leq (1-\delta/2)\frac{n\log(d^{k})}{d}$, and let $\mathcal{E} = \bigcap_{S,\,|S|=s}\mathcal{E}_{S}$. Since $\mathcal{E}$ holds w.h.p., it is enough to show that $X_{S} > 0$ holds with high enough probability on the event $\mathcal{E}_{S}$, for any $S$ of size~$s$. Indeed, we will show
	\begin{equation}\label{eq:prob_bound}
		\prob(X_{S} = 0 \text{ and } \mathcal{E}_{S}) \leq e^{-\Omega(s(\log d)^{2})},
	\end{equation}
	for any $S$ of size $s$, which implies
	\begin{eqnarray*}
		\prob(X_{S} = 0 \text{ for some }S \text{ of size }s) &\leq& \prob(\mathcal{E}^{C}) + \sum_{S,\,|S| = s}\prob(X_{S} = 0 \text{ and }\mathcal{E}_{S})\\
		&\leq& o(1) + \binom{n}{s}e^{-\Omega(s(\log d)^{2})}\\
		&\leq& o(1) + \left(\frac{ne}{(1-\delta) n\log(d^{k})/d^{k}}\right)^{s}e^{-\Omega(s(\log d)^{2})}\\
		&=& o(1) + e^{O(s\log d) - \Omega(s(\log d)^{2})} = o(1).
	\end{eqnarray*}

    To prove \eqref{eq:prob_bound}, consider a fixed $S$ of size $s$ and reveal the neighbourhood of $S$ out to $N_{k-1}(S)$. No edges from $V_{k-1}(S)$ to $[n] \setminus N_{k-1}(S)$ are yet revealed. Conditioned on the partial exposure out to level $k-1$, we may write 
	$$
		X_{S} = \sum_{v \in [n] \setminus N_{k-1}(S)}\unit\{v \text{ has no edge to }V_{k-1}(S)\},
	$$
	where the indicators in the sum are i.i.d.\ Bernoulli random variables with parameter $q$, where $q = (1 - p )^{|V_{k-1}(S)|}$. When $\mathcal{E}_{S}$ holds, using the fact that $1-z = e^{-z(1 + O(z))}$ for $z = o(1)$, we have 
	\begin{eqnarray*}
		q  =(1 - p )^{|V_{k-1}(S)|} & \geq & (1 - p )^{|N_{k-1}(S)|}\\
		&\geq& \exp \left\{ - p (1+O(p)) \frac{(1-\delta/2)n \log(d^{k})}{d} \right\} \\
		&=&\exp\{-(1-(1+o(1))\delta/2)\log(d^{k})\}\\
		&\ge&\exp\{- \log(d^{k}) + 3 \log \log d \}\\
		&=& \frac{ (\log d)^3}{d^{k}}.
	\end{eqnarray*}
	Note that $\mathcal{E}_{S}$ also gives that $|[n] \setminus N_{k-1}(S)| \geq (1-o(1))n$. It follows that 
	$$
		\prob(X_{S} = 0 \text{ and } \mathcal{E}_{S}) \leq \left(1-\frac{(\log d)^{3}}{d^{k}}\right)^{(1-o(1))n} \leq \exp\left\{-(1-o(1))\frac{n(\log d)^{3}}{d^{k}}\right\} \leq e^{-\Omega(s(\log d)^{2})},
	$$
	establishing \eqref{eq:prob_bound}. This finishes the proof of the theorem. 
\end{proof}

\section{Conclusion}

Our results in this work present some interesting directions for future research. Obtaining exact asymptotics for part~(c) of \cref{thm:main_theorem} is one simple proposal. As mentioned in \cref{sec:big_diam_upper_bound}, the upper bound in this case is certainly not tight, and one could improve it mildly by simply taking more care with concentration inequalities. It is also reasonable to expect that the lower bound in this case is not tight, since, as mentioned in the introduction, the greedy algorithm used to construct $k$-independent sets is known to be non-optimal when $k=1$.

Another direction is to cover the gaps in the range of $d$ we consider. While we determine that $\gp(\Gnp)$ has a ``jump discontinuity'' with respect to $d = (n-1)p$ near $d = n^{\frac{1}{2k-1}}$ for each $k \geq 2$, our results say nothing about the behaviour inside a small window around these points, i.e., for $d = n^{\frac{1}{2k-1}+o(1)}$. Extending our results to sparse random graphs, i.e., to $d=n^{o(1)}$ is yet another direction that is wide open. Both could be an interesting (and possibly challenging) problems.

Finally, since the general position number has not previously been studied on random graphs, it would be natural to study it on other random graph models, such as random regular graphs and random geometric graphs.

\bibliographystyle{plainurl}
\bibliography{general_position_refs}

\begin{thebibliography}{10}

\bibitem{Abel2011}
Zachary Abel, Brad Ballinger, Prosenjit Bose, S{\'e}bastien Collette, Vida
  Dujmovi{\'c}, Ferran Hurtado, Scott~Duke Kominers, Stefan Langerman, Attila
  P{\'o}r, and David~R. Wood.
\newblock Every large point set contains many collinear points or an empty
  pentagon.
\newblock {\em Graphs and Combinatorics}, 27(1):47--60, 2011.
\newblock \href {https://arxiv.org/abs/0904.0262} {\path{arXiv:0904.0262}},
  \href {https://doi.org/10.1007/s00373-010-0957-2}
  {\path{doi:10.1007/s00373-010-0957-2}}.

\bibitem{atkinson2004independence}
Geoffrey Atkinson and Alan Frieze.
\newblock On the $b$-independence number of sparse random graphs.
\newblock {\em Combinatorics, Probability and Computing}, 13(3):295--309, 2004.
\newblock \href {https://doi.org/10.1017/S0963548304006108}
  {\path{doi:10.1017/S0963548304006108}}.

\bibitem{Barat2015}
J{\'a}nos Bar{\'a}t, Vida Dujmovi{\'c}, Gwena{\"e}l Joret, Michael~S. Payne,
  Ludmila Scharf, Daria Schymura, Pavel Valtr, and David~R. Wood.
\newblock Empty pentagons in point sets with collinearities.
\newblock {\em SIAM Journal on Discrete Mathematics}, 29(1):198--209, 2015.
\newblock \href {https://arxiv.org/abs/1207.3633} {\path{arXiv:1207.3633}},
  \href {https://doi.org/10.1137/130950422} {\path{doi:10.1137/130950422}}.

\bibitem{bollobas1998random}
B{\'e}la Bollob{\'a}s.
\newblock {\em Random Graphs}.
\newblock Cambridge University Press, second edition, 2001.
\newblock \href {https://doi.org/10.1017/CBO9780511814068}
  {\path{doi:10.1017/CBO9780511814068}}.

\bibitem{bollobas1976cliques}
B{\'e}la Bollob{\'a}s and Paul Erd{\H{o}}s.
\newblock Cliques in random graphs.
\newblock {\em Mathematical Proceedings of the Cambridge Philosophical
  Society}, 80(3):419--427, 1976.
\newblock \href {https://doi.org/10.1017/S0305004100053056}
  {\path{doi:10.1017/S0305004100053056}}.

\bibitem{bollobas2013metric}
B{\'e}la Bollob{\'a}s, Dieter Mitsche, and Pawe{\l} Pra{\l}at.
\newblock Metric dimension for random graphs.
\newblock {\em The Electronic Journal of Combinatorics}, 20(4), 2013.
\newblock Paper P1.
\newblock \href {https://doi.org/10.37236/2639} {\path{doi:10.37236/2639}}.

\bibitem{Bonnet2026}
{\'E}douard Bonnet.
\newblock Large finite point sets have 4 collinear points or a 6-clique, 2026.
\newblock Preprint.
\newblock \href {https://arxiv.org/abs/2608.19468} {\path{arXiv:2608.19468}}.

\bibitem{dereniowski2023edgequeries}
Dariusz Dereniowski, Przemys{\l}aw Gordinowicz, and Pawe{\l} Pra{\l}at.
\newblock Edge and pair queries---random graphs and complexity.
\newblock {\em The Electronic Journal of Combinatorics}, 30(2), 2023.
\newblock Paper P2.34.
\newblock \href {https://doi.org/10.37236/11159} {\path{doi:10.37236/11159}}.

\bibitem{dudek2022localization}
Andrzej Dudek, Sean English, Alan Frieze, Calum MacRury, and Pawe{\l}
  Pra{\l}at.
\newblock Localization game for random graphs.
\newblock {\em Discrete Applied Mathematics}, 309:202--214, 2022.
\newblock \href {https://doi.org/10.1016/j.dam.2021.12.002}
  {\path{doi:10.1016/j.dam.2021.12.002}}.

\bibitem{dudeney1917amusements}
H.~E. Dudeney.
\newblock {\em Amusements in Mathematics}.
\newblock Nelson, London, 1917.

\bibitem{eide2027multiset}
Austin Eide and Pawe{\l} Pra{\l}at.
\newblock Multiset metric dimension of binomial random graphs.
\newblock {\em Discrete Applied Mathematics}, 397:6--15, 2027.
\newblock \href {https://doi.org/10.1016/j.dam.2026.09.010}
  {\path{doi:10.1016/j.dam.2026.09.010}}.

\bibitem{erdos1935combinatorial}
Paul Erd{\H{o}}s and George Szekeres.
\newblock A combinatorial problem in geometry.
\newblock {\em Compositio Mathematica}, 2:463--470, 1935.

\bibitem{frieze2026coloring}
Alan Frieze, Ross~J. Kang, Aditya Raut, Michelle Sweering, and Hilde Verbeek.
\newblock Coloring powers of random graphs.
\newblock arXiv preprint arXiv:2604.14006, 2026.
\newblock \href {https://doi.org/10.48550/arXiv.2604.14006}
  {\path{doi:10.48550/arXiv.2604.14006}}.

\bibitem{frieze2015introduction}
Alan Frieze and Micha{\l} Karo{\'n}ski.
\newblock {\em Introduction to Random Graphs}.
\newblock Cambridge University Press, 2016.
\newblock \href {https://doi.org/10.1017/CBO9781316339831}
  {\path{doi:10.1017/CBO9781316339831}}.

\bibitem{ghosal2026no}
Anubhab Ghosal, Ritesh Goenka, Alexandr Grebennikov, Peter Keevash, Matthew
  Kwan, and Huy~Tuan Pham.
\newblock No-$(k+1)$-in-line problem for $k\geqslant 3$, 2026.
\newblock \href {https://arxiv.org/abs/2607.05255} {\path{arXiv:2607.05255}},
  \href {https://doi.org/10.48550/arXiv.2607.05255}
  {\path{doi:10.48550/arXiv.2607.05255}}.

\bibitem{grebennikov2026no}
Alexandr Grebennikov and Matthew Kwan.
\newblock No-$(k+1)$-in-line problem for large constant $k$.
\newblock {\em Bulletin of the London Mathematical Society}, 58(10), 2026.
\newblock Article e70510.
\newblock \href {https://doi.org/10.1112/blms.70510}
  {\path{doi:10.1112/blms.70510}}.

\bibitem{green2024open}
Ben Green.
\newblock 100 open problems.
\newblock \url{https://people.maths.ox.ac.uk/greenbj/papers/open-problems.pdf},
  2025.
\newblock Updated December 2025.

\bibitem{hall1975some}
Richard~Roxby Hall, Terence~H Jackson, Anthony Sudbery, and Ken Wild.
\newblock Some advances in the no-three-in-line problem.
\newblock {\em Journal of Combinatorial Theory, Series A}, 18(3):336--341,
  1975.

\bibitem{JLR}
Svante Janson, Tomasz {\L}uczak, and Andrzej Ruci{\'n}ski.
\newblock {\em Random Graphs}.
\newblock John Wiley \& Sons, 2000.
\newblock \href {https://doi.org/10.1002/9781118032718}
  {\path{doi:10.1002/9781118032718}}.

\bibitem{kaminski2021mining}
Bogumi{\l} Kami{\'n}ski, Pawe{\l} Pra{\l}at, and Fran{\c{c}}ois Th{\'e}berge.
\newblock {\em Mining Complex Networks}.
\newblock Chapman \& Hall/CRC, 2021.

\bibitem{kara2005chromatic}
Jan K{\'a}ra, Attila P{\'o}r, and David~R Wood.
\newblock On the chromatic number of the visibility graph of a set of points in
  the plane.
\newblock {\em Discrete \& Computational Geometry}, 34(3):497--506, 2005.

\bibitem{kim2015balls}
Younjin Kim, Mohit Kumbhat, Zolt{\'a}n~L{\'o}r{\'a}nt Nagy, Bal{\'a}zs
  Patk{\'o}s, Alexey Pokrovskiy, and M{\'a}t{\'e} Vizer.
\newblock Identifying codes and searching with balls in graphs.
\newblock {\em Discrete Applied Mathematics}, 193:39--47, 2015.
\newblock \href {https://doi.org/10.1016/j.dam.2015.03.018}
  {\path{doi:10.1016/j.dam.2015.03.018}}.

\bibitem{korner1995extremal}
J{\'a}nos K{\"o}rner.
\newblock On the extremal combinatorics of the {Hamming} space.
\newblock {\em Journal of Combinatorial Theory, Series A}, 71(1):112--126,
  1995.

\bibitem{krivelevich2025distancequeries}
Michael Krivelevich and Maksim Zhukovskii.
\newblock Reconstructing random graphs from distance queries.
\newblock In {\em 33rd Annual European Symposium on Algorithms (ESA 2025)},
  volume 351 of {\em Leibniz International Proceedings in Informatics
  (LIPIcs)}, pages 30:1--30:17. Schloss Dagstuhl---Leibniz-Zentrum f{\"u}r
  Informatik, 2025.
\newblock \href {https://doi.org/10.4230/LIPIcs.ESA.2025.30}
  {\path{doi:10.4230/LIPIcs.ESA.2025.30}}.

\bibitem{luczak2010chasing}
Tomasz {\L}uczak and Pawe{\l} Pra{\l}at.
\newblock Chasing robbers on random graphs: Zigzag theorem.
\newblock {\em Random Structures \& Algorithms}, 37(4):516--524, 2010.
\newblock \href {https://doi.org/10.1002/rsa.20338}
  {\path{doi:10.1002/rsa.20338}}.

\bibitem{manuel2018general}
Paul Manuel and Sandi Klav{\v{z}}ar.
\newblock A general position problem in graph theory.
\newblock {\em Bulletin of the Australian Mathematical Society},
  98(2):177--187, 2018.
\newblock \href {https://doi.org/10.1017/S0004972718000473}
  {\path{doi:10.1017/S0004972718000473}}.

\bibitem{odor2021sequential}
Gergely {\'O}dor and Patrick Thiran.
\newblock Sequential metric dimension for random graphs.
\newblock {\em Journal of Applied Probability}, 58(4):909--951, 2021.
\newblock \href {https://doi.org/10.1017/jpr.2021.16}
  {\path{doi:10.1017/jpr.2021.16}}.

\bibitem{pralat2015containment}
Pawe{\l} Pra{\l}at.
\newblock Containment game played on random graphs: Another zig-zag theorem.
\newblock {\em The Electronic Journal of Combinatorics}, 22(2), 2015.
\newblock Paper P2.32.
\newblock \href {https://doi.org/10.37236/4777} {\path{doi:10.37236/4777}}.

\bibitem{James}
James Tuite.
\newblock Personal communication, 2025.

\bibitem{klavvzar2025general}
{Ullas Chandran S.~V.}, Sandi Klav{\v{z}}ar, and James Tuite.
\newblock The general position problem: A survey.
\newblock {\em Ars Mathematica Contemporanea}, 2026.
\newblock \href {https://doi.org/10.26493/1855-3974.3625.8ef}
  {\path{doi:10.26493/1855-3974.3625.8ef}}.

\bibitem{parthasarathy2016geodesic}
{Ullas Chandran S.~V.} and G.~Jaya Parthasarathy.
\newblock The geodesic irredundant sets in graphs.
\newblock {\em International Journal of Mathematical Combinatorics},
  4:135--143, 2016.

\end{thebibliography}

\appendix

\section{Proof of \texorpdfstring{\cref{lem:expansion}}{the expansion lemma}}\label{sec:expansion_proof}

\begin{proof}[Proof of \cref{lem:expansion}]
		Throughout, we let $s = \frac{12n\log(d^{k})}{d^{k}}$ and $n' = n - \frac{s}{2} = (1-o(1))n$. Note that for any $S \subseteq [n]$ of size $s$, the graph $\mathcal{G}(n,p;[n] \setminus S_{\textup{+}})$ is identical in distribution to $\mathcal{G}(n',p)$ (up to a relabelling of vertices). Given $S' \subseteq [n']$, allowing for a mild abuse of notation we write $V_{k-1}(S')$ for the set of vertices at distance exactly $k-1$ from $S'$ in $\mathcal{G}(n',p)$. In particular, for any $S \subseteq [n]$ of size $s$, $|V_{k-1}(S_{-}\,;\,[n] \setminus S_{+})|$ has the same distribution as $|V_{k-1}(S')|$ where $|S'| \subseteq [n']$ has size $s'= \frac{s}{2}$. 
	
	We will show the following: there exists a sequence $\delta = \delta(n) = o(1)$ such that for any fixed $S' \subseteq [n']$ of size $s'= s/2$, 
	\begin{equation}\label{eq:expansion_prob_bound}
		\prob\left((1-\delta)\frac{sd^{k-1}}{2} \leq |V_{k-1}(S')| \leq (1+\delta)\frac{sd^{k-1}}{2} \right) \geq 1 - e^{-\Omega(s(\log d)^{2})}.
	\end{equation}
	Since there are at most $\binom{n}{s} \leq \left( \frac {en}{s} \right)^s \le e^{O(s\log d)}$ choices of $S \subseteq [n]$ of size $s$, the union bound finishes the proof.
	
	Fix a set $S' \subseteq [n']$ of size $s'= \frac{s}{2}$. To prove \eqref{eq:expansion_prob_bound}, we use a standard exploration process which reveals the neighbourhoods of $S'$ in $\mathcal{G}(n',p)$ sequentially. In the first step, we reveal all edges from $S'$ to $[n'] \setminus S'$ in $\mathcal{G}(n',p)$, which fully reveals $V_{1}(S')$; in the second step, we reveal all edges from $V_{1}(S')$ to $[n'] \setminus N_{1}(S')$ to obtain $V_{2}(S')$; etc. To get concentration at level $k-1$, we first need concentration at all levels $j=0,1,\dots,k-2$. To this end, for $j = 0,1,\dots,k-1$, let $\mathcal{E}_{j}$ be the event that 
	$$
		\left(1 - \frac{C\log d}{\sqrt{d}} \right)^{j}\frac{sd^{j}}{2} \leq |V_{j}(S')| \leq \left(1 + \frac{C\log d}{\sqrt{d}} \right)^{j}\frac{sd^{j}}{2}
	$$
	for a constant $C>0$ to be determined. Additionally, let $\mathcal{E}_{\leq j} = \bigcap_{i=0}^{j}\mathcal{E}_{i}$. Note that $\mathcal{E}_{0}$ holds deterministically. Since $k$ is fixed, we have $\left(1 \pm \frac{C\log d}{\sqrt{d}}\right)^{j} = 1+o(1)$ for all $j=0,1,\dots,k-1$, and in particular to show \eqref{eq:expansion_prob_bound} it suffices to show $\mathcal{E}_{k-1}$ holds with probability at least $1-e^{-\Omega(s(\log d)^{2})}.$ 
	
	We will show that for any $j \in \{1, \ldots, k-1\}$
	$$
		\prob(\mathcal{E}_{j}^{C} \text{ and }\mathcal{E}_{\leq j-1}) \leq e^{-\Omega(s(\log d)^{2})}
	$$
	so that 
	$$
		\prob(\mathcal{E}_{k-1}^{C}) \leq \prob(\mathcal{E}_{\leq k-1}^{C}) \leq \sum_{j=1}^{k-1}\prob(\mathcal{E}_{j}^{C} \text{ and }\mathcal{E}_{\leq j-1}) + \prob(\mathcal{E}_{0}^{C}) \leq (k-1)e^{-\Omega(s(\log d)^{2})} = e^{-\Omega(s(\log d)^{2})}
	$$
	which gives \eqref{eq:expansion_prob_bound}.
	
	Note that conditioned on the process up to time $j-1$, $|V_{j}(S')|$ is distributed as a binomial random variable with mean
	\begin{equation}\label{eq:mu_j}
		\mu_{j} := \left(n'-|N_{j-1}(S')|\right)\left(1 - \left(1-\frac{d}{n-1}\right)^{|V_{j-1}(S')|}\right)
	\end{equation}
	(provided that $|N_{j-1}(S')| \leq n'$). Suppose we run the process through step $j-1$ for some $j \in \{1,\dots,k-1\}$, and assume $\mathcal{E}_{\leq j-1}$ holds. Our goal is to show that (i) $\mu_{j}$ is very close to $d|V_{j-1}(S')|$ (deterministically), and (ii) $|V_{j}(S')|$ is very close to $\mu_{j}$ with probability at least $1-e^{-\Omega(s(\log d)^{2})}$. To start, note that  
	$$
		|N_{j-1}(S')| \leq \sum_{i=0}^{j-1}|V_{i}(S')| = O(sd^{j-1}), 
	$$
	and further $|V_{j-1}(S')| = (1+o(1))\frac{sd^{j-1}}{2}$. Now we compute $\mu_{j}$. We note for this computation that for $x \to 0$, we have $(1-x)^{N} = 1 - Nx + O((Nx)^{2})$. Hence, from \eqref{eq:mu_j},
	\begin{eqnarray*}
		\mu_{j} &=& \left(n' - O(sd^{j-1}) \right) \left(1 - \left(1-\frac{d}{n-1} \right)^{|V_{j-1}(S')|} \right)\\
		&=& \left(n - O(sd^{j-1}) \right)\left(\frac{d|V_{j-1}(S')|}{n} + O\left(\left( \frac{d|V_{j-1}(S')|}{n}\right)^{2} \right) \right)\\
		&=&d|V_{j-1}(S')|\left(1 + O\left(\frac{sd^{j}}{n}\right) \right)\\
		&=&d|V_{j-1}(S')|\left(1 + O\left(\frac{\log d}{d}\right) \right)
	\end{eqnarray*}
	where we use $\frac{sd^{j}}{n} \leq \frac{sd^{k-1}}{n} = O\left(\frac{\log d}{d} \right)$ for the error term in the last line. Now we apply the Chernoff bound \eqref{chern3} to show $|V_{j}(S')|$ concentrates around $\mu_{j}$. With $t = s\sqrt{d^{j}}\log d$, the probability that $\big||V_{j}(S')| - \mu_{j}\big|$ exceeds $t$ is at most
	$$
		2\exp\left\{-\frac{t^{2}}{3\mu_{j}} \right\}= 2\exp\left\{-(1+o(1))\frac{2t^{2}}{3sd^{j}} \right\} = e^{-\Omega(s(\log d)^{2})}.
	$$
	Since $\frac{t}{\mu_{j}} = O\left(\frac{\log d}{\sqrt{d^{j}}} \right) = O\left(\frac{\log d}{\sqrt{d}}\right)$, this means $|V_{j}(S')| = \left(1 + O\left(\frac{\log d}{\sqrt{d}} \right) \right)\mu_{j}$ with probability at least $1-e^{-\Omega(s(\log d)^{2})}.$ Since $\mu_{j} = d|V_{j-1}(S')|\left(1 + O\left(\frac{\log d}{d}\right) \right)$, for some sufficiently large constant $C$ (not dependent on $j$) we have
	$$
		\left(1-\frac{C\log d}{\sqrt{d}} \right)d|V_{j-1}(S')| \leq |V_{j}(S')| \leq d|V_{j-1}(S')| \left(1+\frac{C\log d}{\sqrt{d}} \right). 
	$$
	Recursively using $\mathcal{E}_{\leq j-1}$, we get
	$$
		\left(1-\frac{C\log d}{\sqrt{d}} \right)^{j}\frac{sd^{j}}{2} \leq |V_{j}(S')| \leq \left(1+\frac{C\log d}{\sqrt{d}} \right)^{j}\frac{sd^{j}}{2},
	$$
	which is the event $\mathcal{E}_{j}$. It follows that $\prob(\mathcal{E}_{j}^{C} \cap \mathcal{E}_{\leq j-1}) \leq e^{-\Omega(s(\log d)^{2})}$, as desired. This completes the proof of the lemma.
\end{proof}

\end{document}